\documentclass[a4paper,fleqn]{cas-dc}

\usepackage[authoryear,longnamesfirst]{natbib}
\usepackage{tabularx}

\def\tsc#1{\csdef{#1}{\textsc{\lowercase{#1}}\xspace}}
\tsc{WGM}
\tsc{QE}

\newtheorem{theorem}{Theorem}

\newdefinition{rmk}{Remark}
\newproof{proof}{Proof}
\newproof{pot}{Proof of Theorem \ref{thm}}

\usepackage{float}

\usepackage{amsmath}

\begin{document}
\let\WriteBookmarks\relax
\def\floatpagepagefraction{1}
\def\textpagefraction{.001}

\shorttitle{Wildfire Burning}

\shortauthors{Nantel and Meger}

\title [mode = title]{Approximating Wildfires with Graph Burning}  

\tnotemark[1]

\tnotetext[1]{}

\author[1]{Arianne Nantel}[orcid=0009-0004-3688-8811]

\cormark[1]

\fnmark[1]

\ead{arianne.nantel@queensu.ca}

\ead[url]{https://mulab.ai/member/arianne.nantel/}

\credit{}

\affiliation[1]{organization={Queen's University},
            addressline={25 Union St}, 
            city={Kingston},
            postcode={K7L 2N8}, 
            state={Ontario},
            country={Canada}}

\author[2]{Erin Meger}[orcid=0000-0003-3392-8211]

\fnmark[2]

\ead{}

\ead[url]{https://labs.cs.queensu.ca/graph/}

\credit{Supported by the Natural Sciences and Engineering Research Council of Canada NSERC (2025-05700)and by Queen’s University Research Initiation Grant.}

\affiliation[2]{organization={Queen's University},
            addressline={25 Union St}, 
            city={Kingston},
            postcode={K7L 2N8}, 
            state={Ontario},
            country={Canada}}

\cortext[1]{Corresponding author}

\fntext[1]{}

\begin{abstract}
Wildfires are an increasingly devastating natural disaster worldwide, posing significant threats to ecosystems, infrastructure, and human life. One key attribute in determining a forest's susceptibility to wildfire is its dryness. In this paper, we propose a new information diffusion framework, \emph{the Wildfire Burning Model}. This model combines approaches from the graph-burning and linear-threshold models. In Wildfire Burning, each vertex is initially assigned a dryness attribute between 0 and 1. The ignition threshold for a vertex depends on the fraction of its burning neighbours in comparison to its dryness. We define the \emph{fire-spreading number} of a graph to be the number of timesteps it takes to completely burn the graph. When dryness is assigned randomly, this parameter is a random variable. We study the parameter in both random and deterministic settings, providing theoretical upper and lower bounds in the deterministic case. Through random simulations, we evaluate this model on Watts–Strogatz, $G(n,p)$, Preferential Attachment, and Duplication Divergence graphs to assess the impact of network topology on the time it takes to fully burn the graph.

\end{abstract}


\maketitle

\section{Introduction}

As climate change continues to devastate many of the world's forest ecosystems, significant effort has gone into better predicting the patterns of destructive wildfires. These attempts include mathematical, physics-based, and AI-driven approaches  \cite{radke2019firecast} 
\cite{shaddy2024generative} 
\cite{STOREY2021105127}.  Given the complexity of wildfires, current models often focus on one of four main wildfire attributes: fuels, weather, topography, and ignition source \cite{Wildfires}. Considering forest dryness is a simplified way to synthesize both drought and fuel.

Graph Burning is a well-studied discrete-time process on graphs that simulates information diffusion across a network. It builds on other information diffusion models, including the independent cascade model \cite{he2024exploring} and bootstrap percolation \cite{balogh2007bootstrap}. We propose a novel graph searching process that uses two well-known information diffusion models (graph burning and linear-threshold) to create a novel diffusion model based on applications to wildfire management.

\emph{Graph Burning} is a deterministic process that describes how information, viruses, or data can spread through a network; it was introduced by Alon in 1992 \cite{alon1992transmitting} and renamed to graph burning by Roshanbin in 2017 \cite{roshanbin2017burning}. In this model, vertices are in one of two states: either burned or unburned. To start, one vertex is chosen as a source to burn. In each subsequent turn, all neighbourhoods of burning vertices become burned, and then a new additional source is chosen, if available. This process repeats until all the vertices in the graph have burned. We denote the Burning number of a graph $b(G)$ as the minimum number of turns needed for the entire graph to burn. It was conjectured and recently proven that for any finite connected graph $G$ with $n$ nodes that $b(G) \leq\sqrt{n}$ \cite{norin2024burning}. It is important to note that determining the burning number of a graph is NP-Complete \cite{roshanbin2017burning}. Current research has focused on graph classes and random graphs or introducing game dynamics   \cite{bonato2025between} \cite{BurningGameBill} \cite{devroye2025burning} \cite{omar2022burning}.

In \emph{linear threshold models}, information cannot pass from one vertex to another without some additional parameter being surpassed. We define the traditional \emph{Linear Threshold Model} \cite{kempe2003maximizing}. Each vertex $v$ influences its neighbours $w$ based on an edge weight $b({v,w})$. For the neighbourhood of $v$, the sum of all edge weights must be less than 1. Each vertex is then assigned a threshold, $th(v)$, at random from the interval $[0,1]$. We begin with some set of activated nodes. For any given vertex to become active, the sum of the weights of all of its active neighbours must be greater than or equal to its threshold, where $S(v)$ is the set of active neighbours of $v$.

The $r$-\emph{neighbour bootstrap percolation model} is a model of the spread of infection on a graph \cite{bootstrap} \cite{bootstrap2}. It starts with an initial set of infected vertices. At each time step, any vertex with at least $r$ infected neighbours becomes infected. The model is said to percolate if eventually all vertices in the graph become infected. Studies have examined the maximum time required for a given set of initially infected vertices to percolate, as well as the behaviour of the model on different classes of graphs. Much research has focused on $n$×$n$ grids, and researchers have also investigated how the dynamics change for varying values of $r$ \cite{balogh2007bootstrap} \cite{bootstrap} \cite{bootstrap2}.

In this paper, we first introduce the wildfire burning model and define its related parameter, the fire-spreading number of the graph. The first section of this paper focuses on deterministic settings to determine upper and lower theoretical bounds. We then move into a probabilistic approach and define the fire-spreading number in the random case as a random variable. We next simulate this process on a variety of complex network models, and measure the fire-spreading random variable. Finally, we draw conclusions on the fire-spreading random variable based on graph and node properties: density, eccentricity, and clustering.

\section{The Wildfire Burning Model}

For a wildfire to start, four factors must coincide to create fire conditions: an ignition source, continuous fuels, drought and appropriate weather conditions. These drivers will affect the size and spread of a wildfire. Fire weather, in particular, lowers the thresholds for fire ignition. 
Once a fire has ignited, the rate at which it can spread is dependent on the availability of fuel. Human activity across the globe, such as agricultural practices and fire suppression techniques, has increased fuel availability \cite{Wildfires}. Prolonged droughts produce more flammable dead vegetation that can ignite at lower thresholds. Another important fire-weather component is high temperatures, as they decrease vegetation moisture content \cite{Wildfires}. 

To combine each of these factors, we consider the \emph{dryness} of a given forest. Each forest begins with a dryness parameter that increases as it becomes more likely to ignite. This increase comes from nearby fires that continue to burn. This heat dries out neighbouring forests, raising their ignition threshold. This method serves as a proxy for weather, drought, and ignition sources.

We represent a forest network by identifying each forest as a node. If two forests have some interaction (typically modelled by proximity), we consider them adjacent in this network. Thus, adjacent forests have the potential to spread fire from one to another. 

\subsection{Defining the Model}

Given a simple connected undirected graph $G$, we assign each $v \in V(G)$ a \emph{dryness attribute} $f: V(G) \rightarrow [0,1] \in \mathbb{R}$.  We define $\rho \in [0,1]$ to be the \emph{drying rate} for a forest; this is the proportion by which its dryness increases when a fire is nearby for each nearby fire.

At time $t=0$, we begin the initial ignition of the fire. We choose the vertex $u_1$ as the starting node under three paradigms: (1) as a well-defined choice to be the node that has the highest dryness (and if multiple, choosing uniformly at random);
(2) as an optimality choice in the deterministic setting; (3) using a heuristic choice in the simulation models.

We define (1) for consistency, and indicate any deviation from this within the necessary sections of the paper. We select $u_1$ such that $ f(u_1) = \textrm{max}_{v\in V(G)}f(v) $. If there exist multiple vertices satisfying the definition of $u_1$, that is $ f(u_1) = f(u_2) = \textrm{max}_{v\in V(G)}f(v) $, then one such $u_1$ is chosen uniformly at random. For each subsequent time step $t\geq 0$. Let $N_B(u)$ be the set of burning neighbours of the vertex $u$. The proportion $|N_B(u)|/|N(u)|$ represents how much heat the forest $u$ is receiving from adjacent forests. The forest $u$ will burn if this ratio exceeds its dryness. That is, for each $u \in V(G)$, the vertex $u$ will catch fire (and become burning) if  
\[\frac{|N_B(u)|}{|N(u)|} \geq 1 - f(u)\] 

If a vertex $u \in V$ does not meet this threshold, then $u$ will increase its dryness by modifying 
\[f(u)\mathrel{+}= \rho * |N_B(u)|\] 

We assume arbitrarily that $\rho = 0.05$ unless otherwise stated. The process ends once all $v \in V$ have burned. We define the \emph{wildfire number of the graph} as $wf(G)$ to be the minimum number of steps it takes for the process to complete given the initial dryness assigned to $G$. Note that $wf(G)$ is subject to change based on the initial dryness of the graph. In later sections of this paper, we treat $wf(G)$ as a random variable. However, in the theoretical analysis portion, we describe the associated dryness in terms of the optimality of the given result.

\section{Theoretical Results}

In this section, we study the fire-burning number deterministically. In the lower bound, we give a situation for the fastest possible burn, and in the upper bound, the slowest possible. In each case, we describe the initial dryness as it relates appropriately.

In general, we presume that a graph $G$ is assigned some initial dryness for each vertex and some fixed real number $\rho \in (0,1]$ as the drying rate. Notice that we exclude the situation of $\rho = 0$, as the process would then be a special case of  the Linear Threshold Model. In the random model, we will always select $u_1$ as the most dry vertex. In the theoretical analysis, we will have all vertices with equivalent dryness, and will choose the starting node as appropriate for each proof.

\begin{theorem}
    Let $G$ be a finite connected graph with some initial dryness and a drying rate of $\rho \in (0,1]$, then

\[\textrm{diam}(G) \leq wf(G)\]
\end{theorem}

\begin{proof}
    Let $G$ be a connected graph, and $v$ be a vertex that witnesses the diameter, that is, there is some vertex $u \in V(G)$ such that $\textrm{dist}(v,u) = \textrm{diam}(G)$. As this is a lower bound result, we assume that all vertices have dryness $1$, as a smaller dryness would only ever increase the time for burning.
    
    At time-step $t=0$, let vertex $v$ ignite.  Notice that all adjacent vertices are over their burn threshold since each has dryness 1. At $t=1$, all vertices at distance $1$ from vertex $v$ will burn. Similarly, vertices at distance $k$ from $v$ will, in turn, burn at time $t=k$. Since the threshold has already been met, no time is needed to dry out these vertices first. If the threshold had not been met, then the time to burn completely would only increase, and thus would not impact this lower bound. The distance between nodes is the length of the shortest possible path. Therefore, these vertices at distance $k$ from $v$ could not have already been burned in an earlier turn. Suppose for a moment that some vertex $u'$ became burned from a vertex $x$ on a turn earlier than $t = \textrm{dist}(v,u') = k$, say at $t = t_0 < k-1$. Then, there would be a path from $v$ to $x$ of length at most $t_0 < k-1$, so there is a shorter path from $v$ to $u'$ through $x$ and thus $u'$ would have distance $t_0 +1 < k$ from $v$, a contradiction.    
    
    This process continues until we reach $u$. This node is distance of diam$(G)$ away from vertex $v$, and thus will burn at time-step $\textrm{diam}(G)$.  \qed
\end{proof}

We next show an upper bound on the fire-spreading number, showing that this parameter is well-defined in all cases. 

\begin{theorem}
    Let $G$ be a finite connected graph, with maximum degree $\Delta(G)$, diameter, $\textrm{diam}(G)$, and drying rate $\rho \in (0,1]$, then

\[wf(G) \leq \frac{1-\frac{1}{\Delta(G)}}{\rho}*\textrm{diam}(G) + 1\]

\end{theorem}

\subsubsection{Upper bound proof}

\begin{proof}
    Let $G$ be a graph, and $v$ be a vertex that witnesses the diameter. As this is an upper bound, we assume all vertices have dryness 0.
    
    We first consider the number of steps it takes to burn the vertices at distance 1. Since $v$ is burning, each neighbour increases its dryness by $\rho$ each time step. Suppose $u$ will eventually become the first neighbour of $v$ to burn. The vertex $u$ has only 1 burning neighbour, and so it will not become burning for $s$-many steps, where $s$ satisfies

    \begin{align*}
        1 - \rho \cdot s & \leq  \frac{1}{\textrm{deg}(u)}\\
        1 -\frac{1}{\textrm{deg}(u)} & \leq \rho \cdot s\\
        1 - \frac{1}{\Delta(G)} \leq 1 -\frac{1}{\textrm{deg}(u)} & \leq \rho \cdot s \\
        \frac{ 1 - \frac{1}{\Delta(G)}}{\rho} &\leq s\\
    \end{align*}

    Thus, $u$ will not become burning until at least $s$-many steps have passed. 

    We next consider the vertices along the diameter path, which we label $\{u, u_2, \ldots, u_{\textrm{diam}(G)}\}$. In the worst case, each vertex $u_i$ has only neighbours later on in the path. Thus, when a neighbour of $u_i$ is burning, it is the unique burning neighbour. For each such $u_i$, we will require $s$-many turns as computed above. 

    Finally, we require one additional turn so that the final vertex along the diameter can catch fire once it has become dry enough. \qed

\end{proof}

In this section, we have well defined both an upper and lower bound for this parameter on general graphs. We notice that these bounds often depend on the diameter, as this upper bounds the time it takes to traverse the graph from vertex to vertex. It is further impacted by the degrees within the graph. However, the degrees within the graph play both a positive and negative role, as can be seen in the upper bound. While more adjectives can contribute to faster drying, a higher degree also increases the threshold required to accept burning.

\section{Simulation Results}

In this section, we will explore the wildfire burning random variable on a selection of complex network models. These simulations will generate connected graph models, randomly assign initial dryness, and measure the time it takes to burn the entire graph. For these simulations, we start the fire at the vertex with maximum dryness.  

\subsection{Methodology}

We ran a set of simulations by generating one of four complex network models: Watts-Strogatz, Preferential Attachment Barab\'asi-Albert, $G(n,p)$, and Duplication Divergence \cite{fanbook}, ensuring that only connected graphs were observed. For each network model, we generated multiple instances using varying parameters, each with $30$ vertices, and on each individual graph, we ran the Wildfire Burning Model $50$ times, measuring $wf(G)$, generating a total of $500$ simulations for each set of parameter configurations and graph type. During the simulations, we tracked the density, clustering, and eccentricity from the starting vertex for each graph.

We denote the \emph{density} by the number of edges in the graph divided by the maximum number of edges that can appear.\[D(G) = \frac{2|E|}{|V|(|V|-1)}.\] 
We can expect that the more edges a graph contains, the faster the fire will spread, regardless of the dryness of the vertices. The more connections that appear between the vertices, the faster the vertices will dry, as there is an increased chance that they will be neighbours of a burning vertex.

We denote clustering as the extent to which the neighbourhood of a vertex is connected. \[ C(v) = \frac{2E_v}{k_v(k_v - 1)}\] 
We hypothesize that as the clustering coefficient increases, the number of steps required to burn the graph should decrease across all models, except for the Duplication Divergence graphs, as their clustering is zero. The more connected a neighbourhood is, the higher the odds of being connected to a burning vertex. This means that even very dry vertices will quickly increase in dryness and ultimately burn, leading to quicker spread throughout the graph.

Finally, we study the eccentricity of the starting vertex. Eccentricity is the length of the longest shortest path from the starting vertex to every other vertex. \[ e(v) = \max_{u \in V} d(v,u)\] 
Eccentricity is an interesting attribute to examine because, under our assumptions, the slowest burning can occur from the starting vertex to the vertex that is farthest away. By the definition of eccentricity, we assume that the fire will spread much more slowly if it has high eccentricity, compared to a tightly connected graph.

\subsection{Results}
During the simulations, we tracked the density, clustering, and eccentricity from the starting vertex for each graph. We implemented the model in Python using NetworkX, set the dryness of each vertex using the pseudo-random Random function \cite{Python}, and we set $\rho = 0.05$. The results of these simulations are summarized in the following tables. We present these results first by model, and then in aggregate. 

\begin{table}[htbp]
\centering
\begin{tabularx}{\columnwidth}{llXXXXX}
\hline
\textbf{$k$}  & \textbf{$p$} & \textbf{Density} & \textbf{Clust.} & \textbf{Ecc.} & \textbf{Mean $wf(G)$} & \textbf{St. Dev.} \\

\hline
3 \; & 0.1 \; & 0.069 & 0.000 & 15.340 & 60.088 & 17.469 \\
5 \; & 0.1 \; & 0.138 & 0.395 & 5.362 & 20.226 & 4.812 \\
7 \; & 0.1 \; & 0.207 & 0.456 & 3.720 & 13.572 & 3.024 \\
9 \; & 0.1 \; & 0.276 & 0.527 & 3.146 & 11.198 & 2.496 \\
\hline
3 \; & 0.4 \; & 0.069 & 0.000 & 11.214 & 51.554 & 15.483 \\
5 \; & 0.4 \; & 0.138 & 0.188 & 4.092 & 15.972 & 4.166 \\
7 \; & 0.4 \; & 0.207 & 0.254 & 3.082 & 11.484 & 2.818 \\
9 \; & 0.4 \; & 0.276 & 0.305 & 2.828 & 9.672 & 2.282 \\
\hline
3 \; & 0.7 \; & 0.069 & 0.012 & 10.044 & 47.628 & 15.362 \\
5 \; & 0.7 \; & 0.138 & 0.141 & 3.972 & 15.085 & 3.972 \\
7 \; & 0.7 \; & 0.207 & 0.189 & 2.990 & 10.998 & 2.977 \\
9 \; & 0.7 \; & 0.276 & 0.262 & 2.704 & 9.312 & 2.166 \\
\hline

\end{tabularx}
\caption{Mean and standard deviation of the number of burning steps for simulations on Watts-Strogatz graphs with varying rewiring probability \(p\) and values of \(k\). The graph density remains constant across all values of \(p\) when \(k\) remains constant. }
\label{table:WS}
\end{table}

For the Watts-Strogatz graph, we ran the model over varying values of $p$ and $k$, where $k$ determines the number of neighbours each vertex initially connects to, and $p$ represents the probability of rewiring an edge. The values of $k$ chosen were $3$, $5$, $7$ and $9$. These values were chosen to get a good sample of sparse to densely connected graphs. For each value of $k$, we ran the model with $p$ set to $0.1$, $0.4$, or $0.7$. As can be seen in Table~\ref{table:WS}, changing the value of $p$ has no effect on the density or clustering of the graph, and only a small effect on the eccentricity of the starting vertex. This can be attributed to the fact that the number of edges between each vertex is dependent on the value of $k$, not the rewiring probability $p$. As seen in Figures~\ref{fig:P0.1Density}, ~\ref{fig:P0.4Density} and~\ref{fig:P0.7Density}, as $k$ increases so does the density. In Figures~\ref{fig:P0.1Clustering}, ~\ref{fig:P0.4Clustering} and~\ref{fig:P0.7Clustering}, we can see a similar trend. As $k$ increases so does the clustering, with a visible separation when $k = 3$ versus the other parameter values for $k$. We see much more variation in the clustering coefficient when $k = 5,7,9$. Lastly, in Figures~\ref{fig:P0.1Eccentricity}, ~\ref{fig:P0.4Eccentricity} and~\ref{fig:P0.7Eccentricity}, as the values of $k$ increase, the eccentricity of the starting vertex decreases. Similarly, for the clustering coefficient, we see a large difference between the eccentricity for $k = 3$ and the other values of $k$. In this case, we see much more variability in the eccentricity of the starting vertex when $k=3$. These results are consistent, as there are more edges between the vertices as $k$ increases, resulting in higher density, clustering and a lower eccentricity of the starting vertex, ultimately producing faster average burn spread across the graph. We also observe that as $k$ and $p$ increase, the variability in the average number of steps needed to burn the graph decreases.

\begin{table}[htbp]
\centering
\begin{tabularx}{\columnwidth}{lXXXXX}
\hline
\textbf{$p$} & \textbf{Density} & \textbf{Clust.} & \textbf{Ecc.} & \textbf{Mean $wf(G)$} & \textbf{St. Dev.} \\
\hline
0.1 & 0.115 & 0.089 & 4.728 & 18.838 & 6.382 \\
0.3 & 0.2979 & 0.296 & 2.610 & 9.276 & 2.337 \\
0.6 & 0.603 & 0.607 & 2.000 & 6.866 & 1.411 \\
0.9 & 0.904 & 0.905 & 1.946 & 5.842 & 1.004 \\
\hline

\end{tabularx}
\caption{Mean and standard deviation of the number of burning steps for simulations on GNP graphs. The probability \(p\) of an edge between any two vertices increases the graph density and clustering, but reduces the eccentricity of the starting vertex, thereby accelerating spread as \(p\) grows.}
\label{table:GNP}
\end{table}

In the $G(n,p)$ model, we observe similar trends. We varied the probability $p$ that an edge exists between two vertices. The values chosen for $p$ were $0.1 $, $0.3$, $0.6$ and $0.9$. Once again, these values were chosen to span the range from very sparsely connected graphs ($p = 0.1$) to densely connected graphs ($p = 0.9 $). As we can see in Figures~\ref {fig:GNPDensity} and ~\ref{fig:GNPClustering}, a constant value of $p$ produces graphs with similar density and clustering, leading to the four visible clusters in those graphs. From Figure~\ref{fig:GNPEccentricity}, we can see that as $p$ increases, the eccentricity of the starting vertex decreases. As seen in Table~\ref{table:GNP}, as $p$ increases, the density and clustering increases, leading to a decrease in the average number of steps for the graph to burn. This is consistent with what we believe would occur. As the value of $p$ increases, the number of edges in the graph increases, allowing the fire to propagate faster. As in Watts-Strogatz graphs, the more edges there are in the graph, the more likely a vertex is to be a neighbour of a burning vertex, leading it to dry out and eventually burn more rapidly. We also see that as $p$ increases, there is less variation in the average number of steps taken.

\begin{table}[htbp]
\centering
\begin{tabularx}{\columnwidth}{lXXXXX}
\hline
\textbf{$m$} & \textbf{Density} & \textbf{Clust.} & \textbf{Ecc.} & \textbf{Mean $wf(G)$} & \textbf{St. Dev.} \\
\hline
2 & 0.129 & 0.235 & 3.690 & 14.536 & 4.650 \\
5 & 0.287 & 0.399 & 2.608 & 9.296 & 2.725 \\
10 & 0.460 & 0.584 & 2.034 & 7.556 & 1.876 \\
\hline

\end{tabularx}
\caption{Mean and standard deviation of the number of burning steps for simulations on Barab\'asi–Albert graphs. Increasing \(m\), the number of edges each new vertex adds, increases the graph density and clustering but reduces the eccentricity of the starting vertex. This results in faster burning.}
\label{table:PA}
\end{table}

For the Barab\'asi–Albert graphs, we varied the $m$ parameter, varying the number of edges each new vertex adds to the graph. $m$ was chosen in relation to the total number of vertices in the graph. For our simulations, we used graphs with 30 vertices, so $m$ was set to $2$, $5$, and $10$. As observed in Figure~\ref{fig:PADensity}, the density of the generated graph remains constant for each value of $m$. In Figure~\ref{fig:PAClustering} we can see that, unlike the density, static values of $m$ do produce varying clustering coefficients, but there is little to no overlap in clustering coefficients between $m$ values. In Figure~\ref{fig:PAEccentricity} we see that static $m$ values also produce varying clustering coefficients with some overlap between the different $m$ values. In Table~\ref{table:PA} we see that as $m$ increases, $wf(G)$ decreases. As $m$ increases, the number of connections between vertices increases, leading to the fire spreading more rapidly.

\begin{table}[htbp]
\centering
\begin{tabularx}{\columnwidth}{lXXXXX}
\hline
\textbf{$p$} & \textbf{Density} & \textbf{Clust.} & \textbf{Ecc.} & \textbf{Mean $wf(G)$} & \textbf{St. Dev.} \\
\hline
0.2 & 0.079 & 0.000 & 5.302 & 26.386 & 9.809 \\
0.4 & 0.097 & 0.000 & 4.598 & 19.892 & 9.088 \\
0.6 & 0.157 & 0.000 & 3.698 & 13.082 & 5.762 \\
0.8 & 0.189 & 0.000 & 3.268 & 12.008 & 5.502 \\
\hline

\end{tabularx}
\caption{Mean and standard deviation of the number of burning steps for simulations on Duplication–Divergence graphs. Increasing \(p\), the probability that duplicated edges are retained, increases the graph density and reduces the eccentricity of the starting vertex. This results in faster burning. Clustering remains $0$ for all values of \(p\).}
\label{table:DD}
\end{table}

Finally, we examined Duplication–Divergence, varying the $p$ parameter. $p$ represents the probability that duplicated edges are retained; increasing $p$ creates denser graphs. The $p$ values we chose to examine were $0.2$, $0.4$, $0.6$ and $0.8$. These values were chosen to span a range from sparsely connected graphs ($p = 0.2$) to densely connected graphs ($p = 0.8$). As observed in Figures~\ref{fig:DDDensity} and ~\ref{fig:DDEccentricity}, this graph model produces a wider range of density and eccentricity of the starting vertex based on the parameter $p$. In the density graph we observe a higher variability in density for larger $p$ values while we notice the opposite in the eccentricity graph. Despite the more wide-ranging distribution of density and eccentricity, as seen in Table~\ref{table:DD}, as the parameter $p$ increases, we see a decrease in the average $wf(G)$. As in the $G(n,p)$ graphs, as $p$ increases, the likelihood that an edge is conserved increases, leading to more edges in the graph and, in turn, allowing the fire to spread more quickly.

\section{Analysis of Results}

In Section~4, we observed how the density, clustering and the eccentricity of the starting vertex affect $wf(G)$ across four different graph generation methods: The Watts--Strogatz model, the $G(n,p)$ model, the Barab\'asi–Albert model and the Duplication-–Divergence model. Our simulations revealed similar trends throughout. An increase in the density and the average clustering coefficient of a graph $G = (V,E)$ resulted in a decrease in the $wf(G)$. This was expected, as an increase in either attribute leads to more connections throughout the graph, which in turn leads to faster spread, since there are more ways to reach any given vertex. Similarly, a decrease in eccentricity led to a decrease in the $wf(G)$. This was also expected, as a larger eccentricity implies longer paths from the starting vertex, increasing the likelihood that vertices can only be reached in limited ways and causing the fire to spread more slowly.

To further explore these results, we conducted a correlation analysis and an $R^2$ linear regression analysis. We discuss these analyses together, as they reveal similar trends.

Table~\ref{table:Correlation} displays the correlation coefficients for each of the four graph models. These coefficients represent the strength of the linear relationship between each graph attribute and $wf(G)$. Table~\ref{table:R^2} displays the $R^2$ values for each of the four graph models. These values represent how much of the variation in $wf(G)$ can be explained by each attribute. The correlation coefficients indicate the direction and strength of the relationship, while the $R^2$ values indicate how well an attribute explains variation in the dependent variable. We measured the correlation coefficient and the $R^2$ regression for each graph type using the Pandas library in Python.

Across all models, the eccentricity of the starting vertex has the strongest correlation, and it is also the only positive correlation. Generally, for a graph $G(V,E)$, regardless of its generation method, as the eccentricity of the starting node decreases, so does $wf(G)$. We observe the strongest correlation between eccentricity and $wf(G)$ in the Watts-Strogatz model. This is most likely due to its construction. In Watts-Strogatz graphs, each vertex has $k$ neighbours, meaning that each vertex has a similar influence during the burning process. In graphs such as the Barab\'asi-Albert model, highly connected vertices can have significantly more influence on the spread. These densely connected vertices allow faster spreading, regardless of the starting vertex's eccentricity. 
The correlations between the density and $wf(G)$, and between the clustering and $wf(G)$, are less significant. However, it is worth mentioning that the negative correlation is consistent with the observations made in the results section. As density and clustering increase, we see a decrease in the $wf(G)$ number. This is due to the fact that by the definition of density and clustering, as they increase, we have more connections throughout the graph, allowing for faster spread.

Our statistical analysis also revealed that other factors may be driving the spread. In graph models like the Barab\'asi–Albert and the duplication-divergence model, we observed that the $R^2$ values are relatively low. This indicates that variations in density, clustering, and eccentricity do not sufficiently explain the variation in $wf(G)$. This was unexpected, as in the other graph models we observe a stronger relationship. We leave this as an open question: What other factor could be influencing the changes in $wf(G)$.

Our analysis was limited to observing four graph models with 30 vertices and fixed parameters, providing only a limited view of the algorithm's behaviour. Furthermore, the statistical analysis assumes a linear relationship in the data, which may not be accurate. Future work could include a more in-depth analysis using a wider range of simulations and parameters to produce more comprehensive insights.

\begin{table}[htbp]
\centering
\begin{tabularx}{\columnwidth}{lXXXX}
\hline
 & \textbf{WS} & \textbf{$G(n,p)$} & \textbf{BA} & \textbf{DD} \\
\hline
Density      & -0.761 & -0.703 & -0.638 & -0.576 \\
Clustering   & -0.656 & -0.708 & -0.597 & N/A   \\
Eccentricity & 0.934 & 0.858 & 0.701 & 0.728 \\
\hline

\end{tabularx}
\caption{Table showing the correlation coefficient between the average number of steps taken and the density, the clustering and the eccentricity across all tests}
\label{table:Correlation}
\end{table}

\begin{table}[htbp]
\centering
\begin{tabularx}{\columnwidth}{lXXXX}
\hline
 & \textbf{WS} & \textbf{$G(n,p)$} & \textbf{BA} & \textbf{DD} \\
\hline
Density      & 0.579 & 0.495 & 0.408 & 0.332 \\
Clustering   & 0.431 & 0.501 & 0.357 & N/A   \\
Eccentricity & 0.873 & 0.736 & 0.492 & 0.530 \\
\hline

\end{tabularx}
\caption{Table showing the $R^2$ regression values between the average number of steps taken and the density, the clustering and the eccentricity across all tests}
\label{table:R^2}
\end{table}

\section{Conclusions and Future Work}

This model is highly relevant in the area of Graph Searching, as it extends the well-studied Graph Burning problem by introducing a linear threshold, thereby enabling broader applications. From a theoretical standpoint, the natural next step is to improve the upper bound by leveraging the underlying graph structure for certain families of graphs. In future work, we would like to develop a deterministic algorithm to exactly compute $wf(G)$ for a class of graphs and analyze its complexity. It is clear that the structure of the graph has a large impact on how $wf(G)$ changes, having more insight into specific classes could be an interesting avenue. It would also be interesting to determine exact bounds for planar graphs and other minor-closed classes.

This is the first model that uses a graph network to model the spread of wildfires. There is potential for this kind of model in future research to help inform and protect from natural disasters. Using a model of this kind can help predict when the fire will spread to the next area, thereby enabling firefighters to focus their resources on the most vulnerable areas. Future models can improve on these early results by including variables such as wind shear and fuel. Focusing on upper and lower bounds can inform how quickly a fire could spread and support resource management. 

A natural extension of this research would be to include data represented in the edges. For example, each edge could represent the conditions between individual forests, allowing different values of $\rho$ and thereby simulating both a linear threshold model and a network flow problem. Network flow problems are a fundamental research area in combinatorial optimization \cite{fourbills} \cite{ahuja1993network} \cite{williamson2019network}.

Furthermore, applied wildfire modelling would seek real-world forest data to benchmark the model's accuracy. These benchmarks could be used to fine-tune the algorithm's parameters (dryness and the dryness factor $\rho$) to obtain values that closely match those of real-world fires. To better model real wildfires, the model should next incorporate the three other factors that heavily influence wildfire spread: ignition sources, continuous fuel, and weather. Applying critical node detection algorithms to this model, once calibrated on real-world data, would identify which forests are most critical to protect.

\section*{Acknowledgments}
Meger was supported by NSERC 2025-05700.

\bibliographystyle{cas-model2-names}

\bibliography{bibliography}

\clearpage
\appendix
\makeatletter
\renewenvironment{figure}[1][]{%
  \par\noindent\begin{minipage}{\columnwidth}%
  \def\@captype{figure}\sffamily\small
  \long\def\@makecaption##1##2{\vskip6pt\noindent\textbf{##1:} ##2\par}}{%
  \end{minipage}\par\vspace{14pt}}
\makeatother
\setkeys{Gin}{height=0.2\textheight,keepaspectratio}

\section{Additional Tables and Graphs}

\begin{figure}[htbp]
    \centering
    \includegraphics[width=0.85\linewidth]{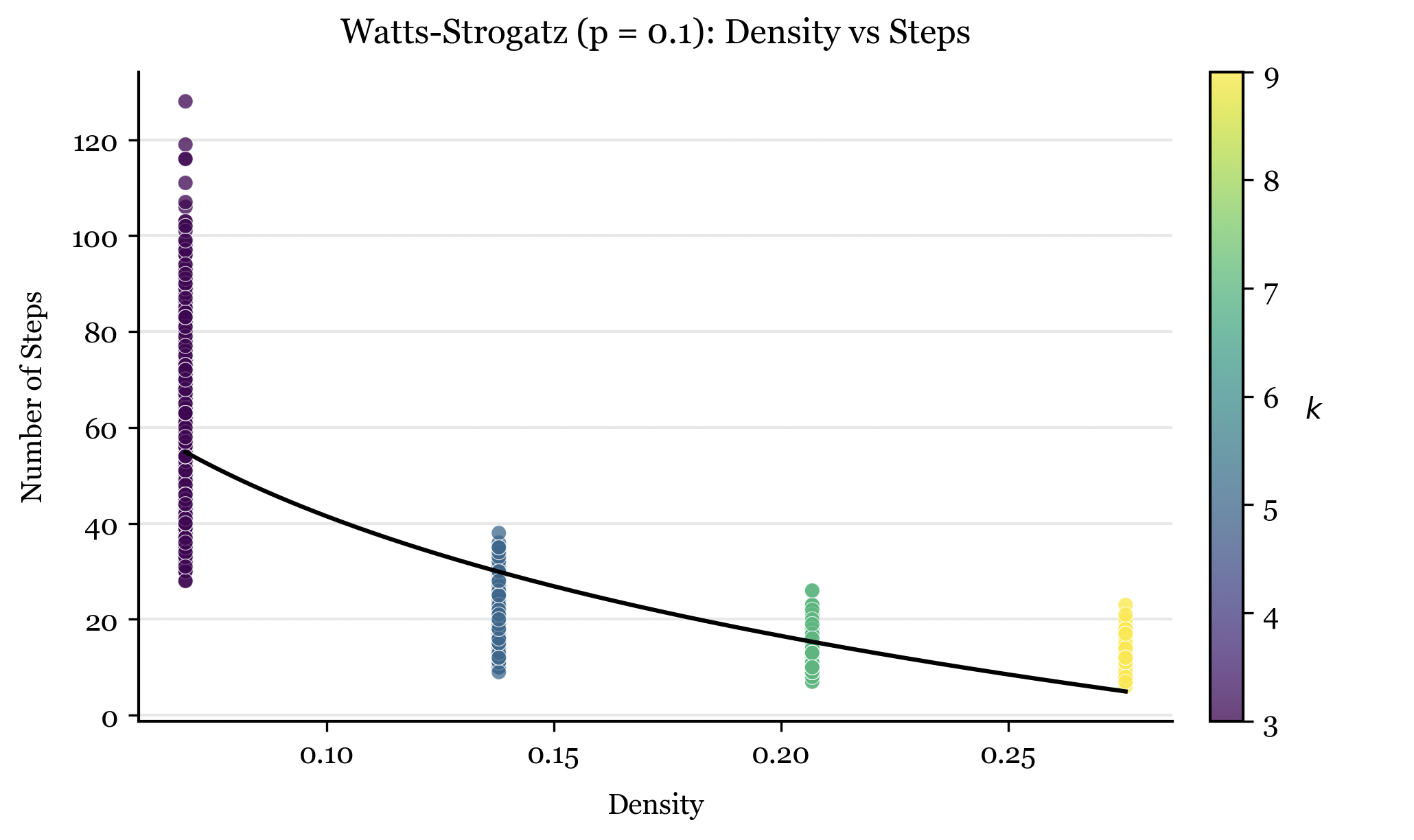}
    \caption{Watts-Strogatz model of $wf(G)$ compared to Density for all tests when $p = 0.1$.}
    \label{fig:P0.1Density}
\end{figure}

\begin{figure}[htbp]
    \centering
    \includegraphics[width=0.85\linewidth]{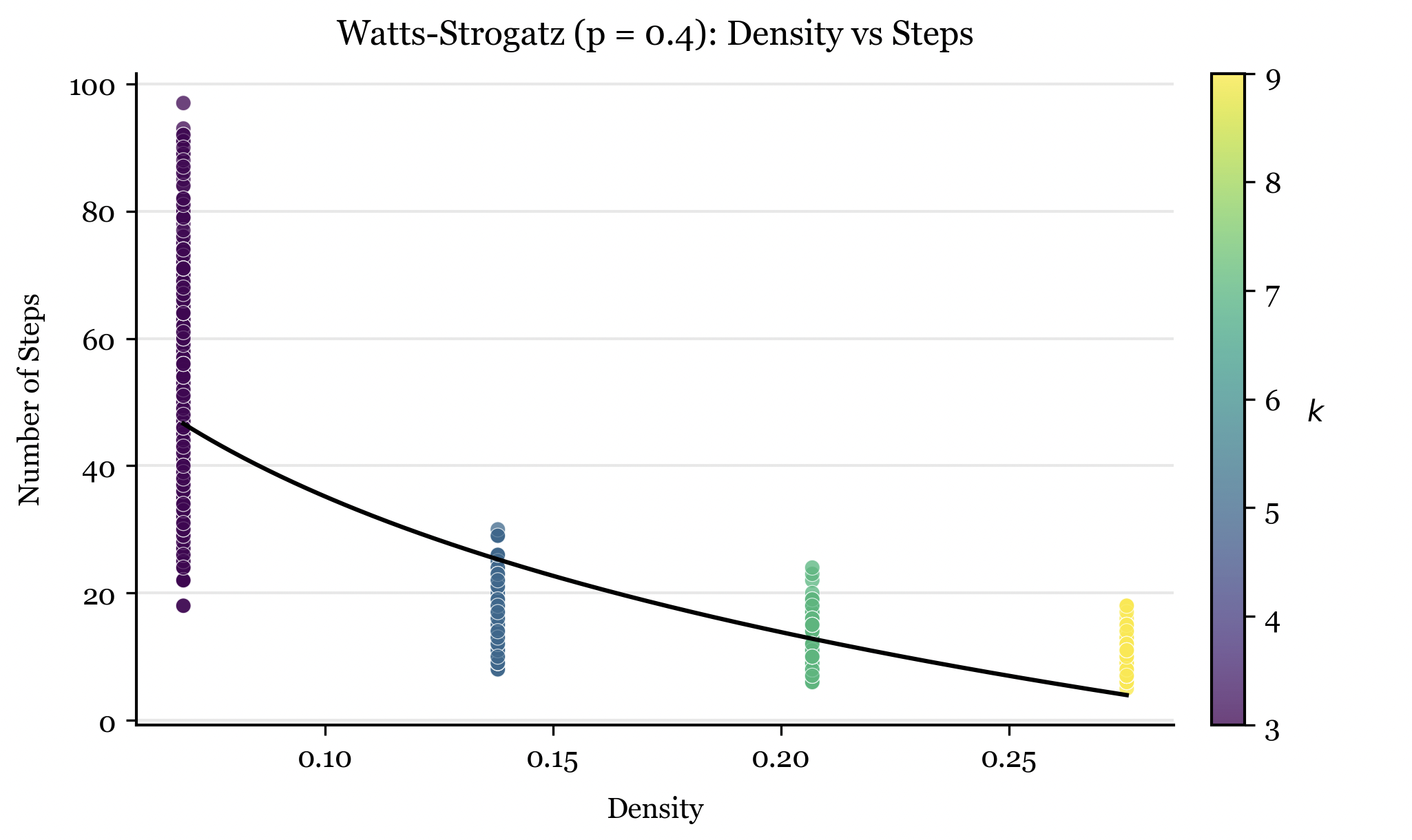}
    \caption{Watts-Strogatz model of $wf(G)$ compared to Density for all tests when $p = 0.4$.}
    \label{fig:P0.4Density}
\end{figure}

\begin{figure}[htbp]
    \centering
    \includegraphics[width=0.85\linewidth]{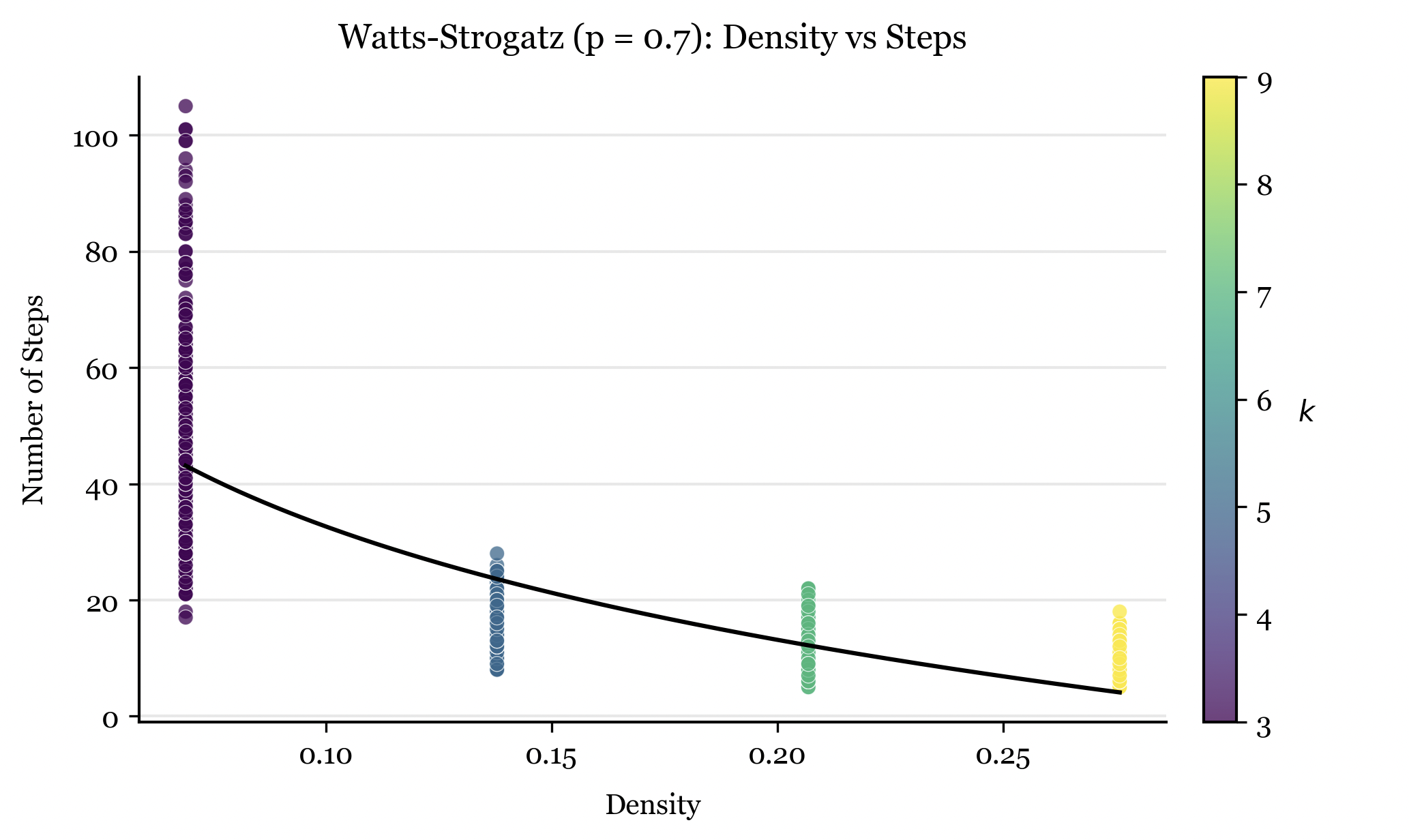}
    \caption{Watts-Strogatz model of $wf(G)$ compared to Density for all tests when $p = 0.7$.}
    \label{fig:P0.7Density}
\end{figure}

\newpage

\begin{figure}[htbp]
    \centering
    \includegraphics[width=0.85\linewidth]{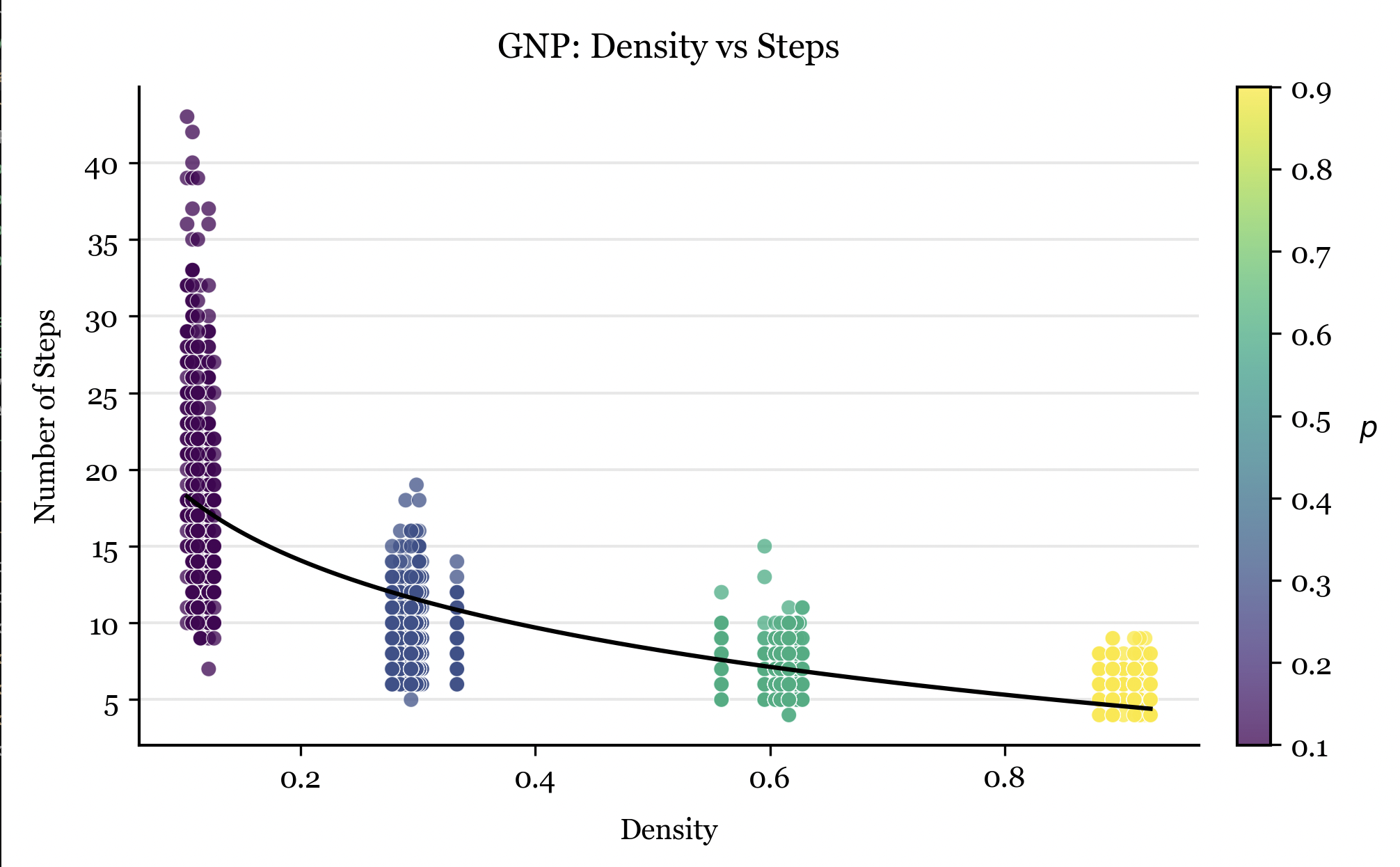}
    \caption{$G(n,p)$ model of $wf(G)$ compared to Density for all tests.}
    \label{fig:GNPDensity}
\end{figure}

\begin{figure}[htbp]
    \centering
    \includegraphics[width=0.85\linewidth]{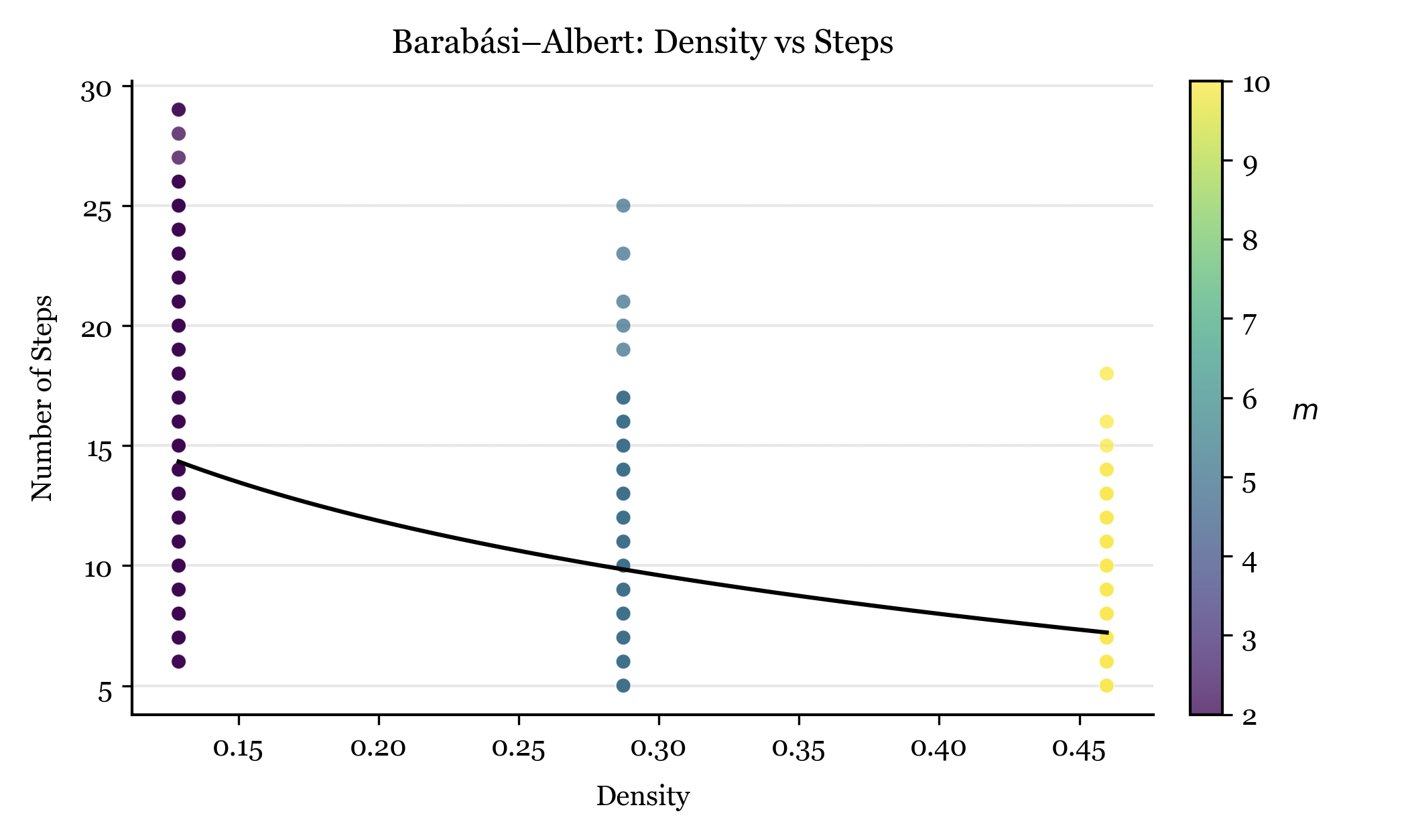}
    \caption{Barab\'asi–Albert model of $wf(G)$ compared to Density for all tests.}
    \label{fig:PADensity}
\end{figure}

\begin{figure}[htbp]
    \centering
    \includegraphics[width=0.85\linewidth]{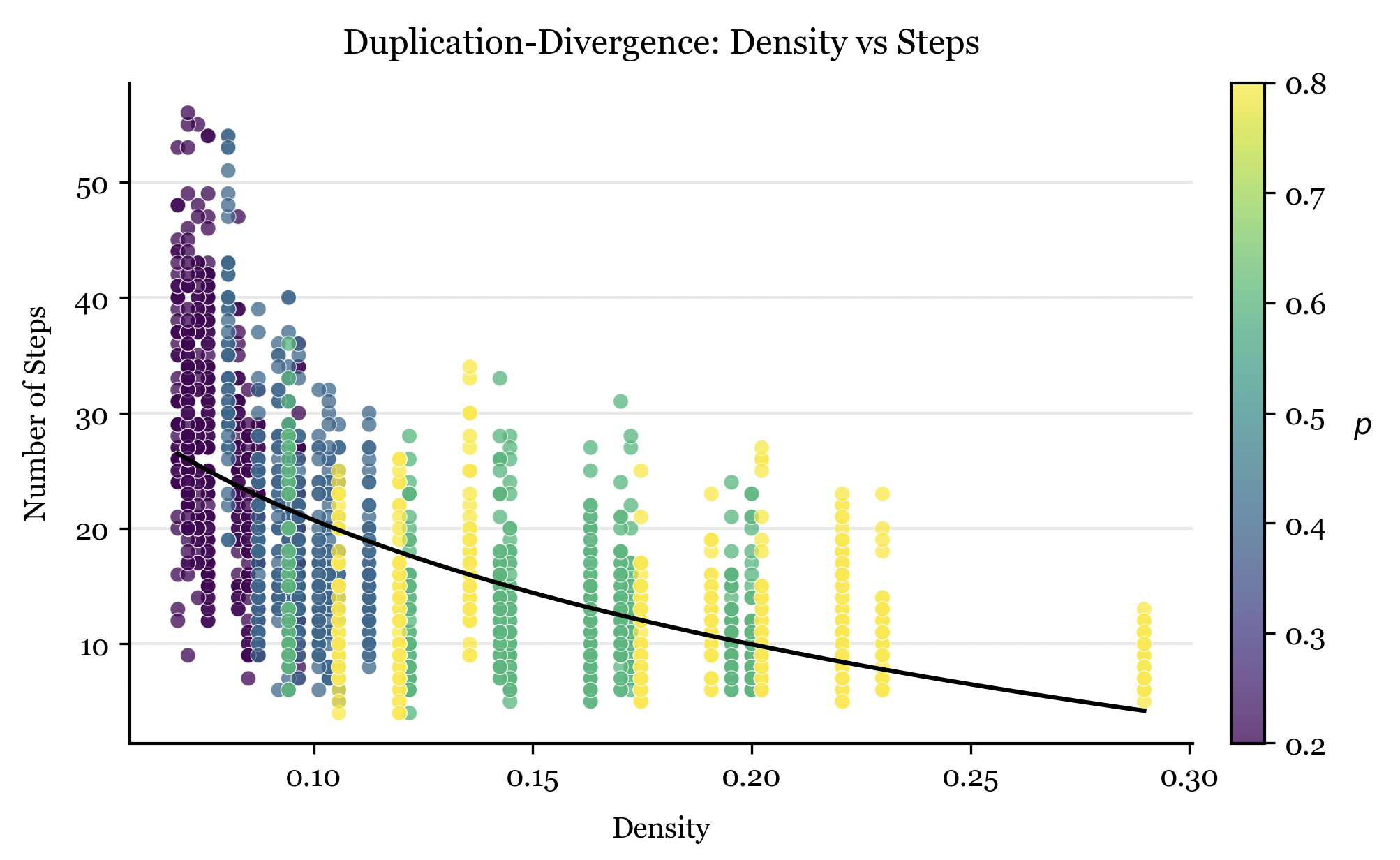}
    \caption{Duplication–Divergence model of $wf(G)$ compared to Density for all tests.}
    \label{fig:DDDensity}
\end{figure}

\clearpage

\begin{figure}[htbp]
    \centering
    \includegraphics[width=0.85\linewidth]{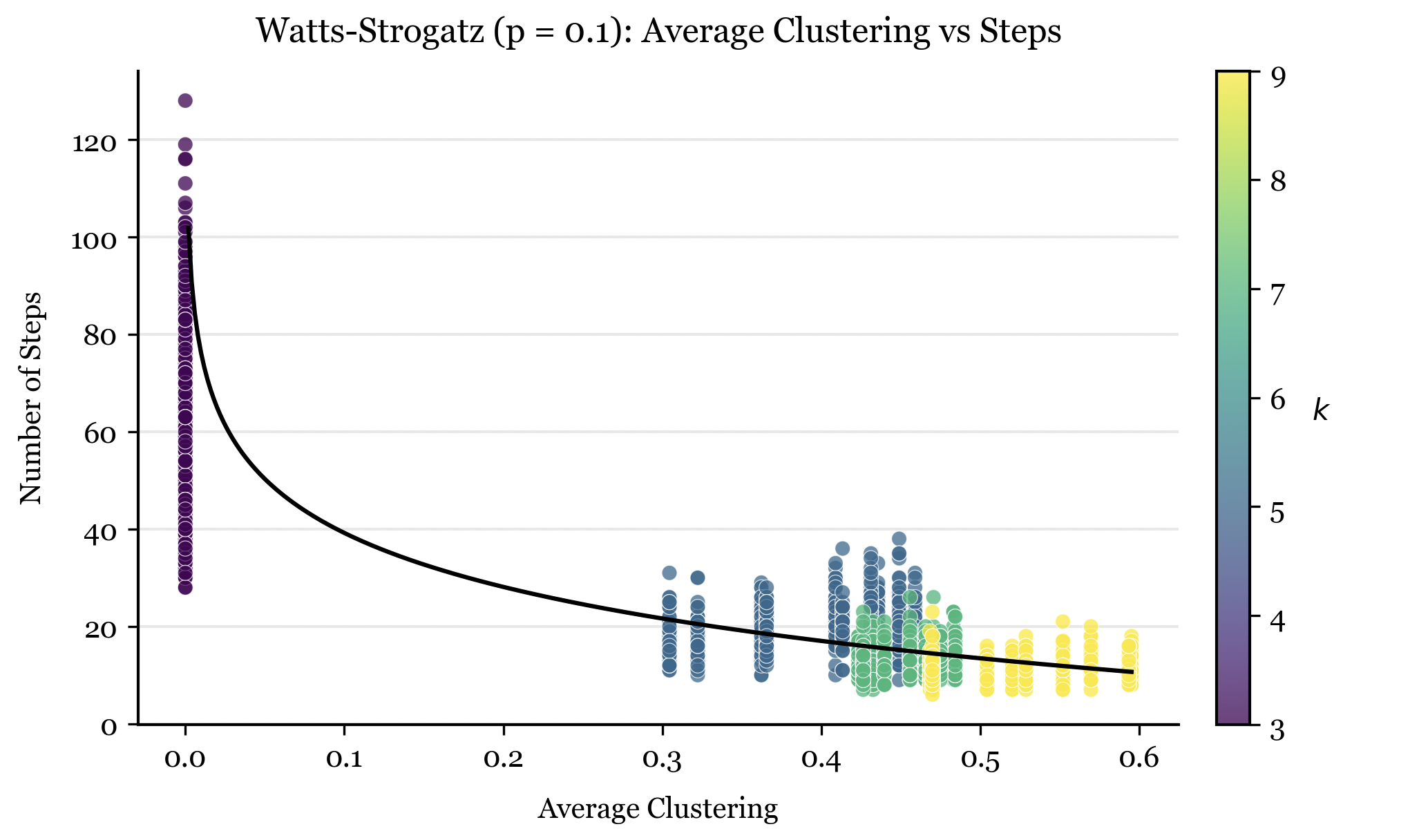}
    \caption{Watts-Strogatz model of $wf(G)$ compared to the average clustering for all tests when $p = 0.1$.}
    \label{fig:P0.1Clustering}
\end{figure}

\begin{figure}[htbp]
    \centering
    \includegraphics[width=0.85\linewidth]{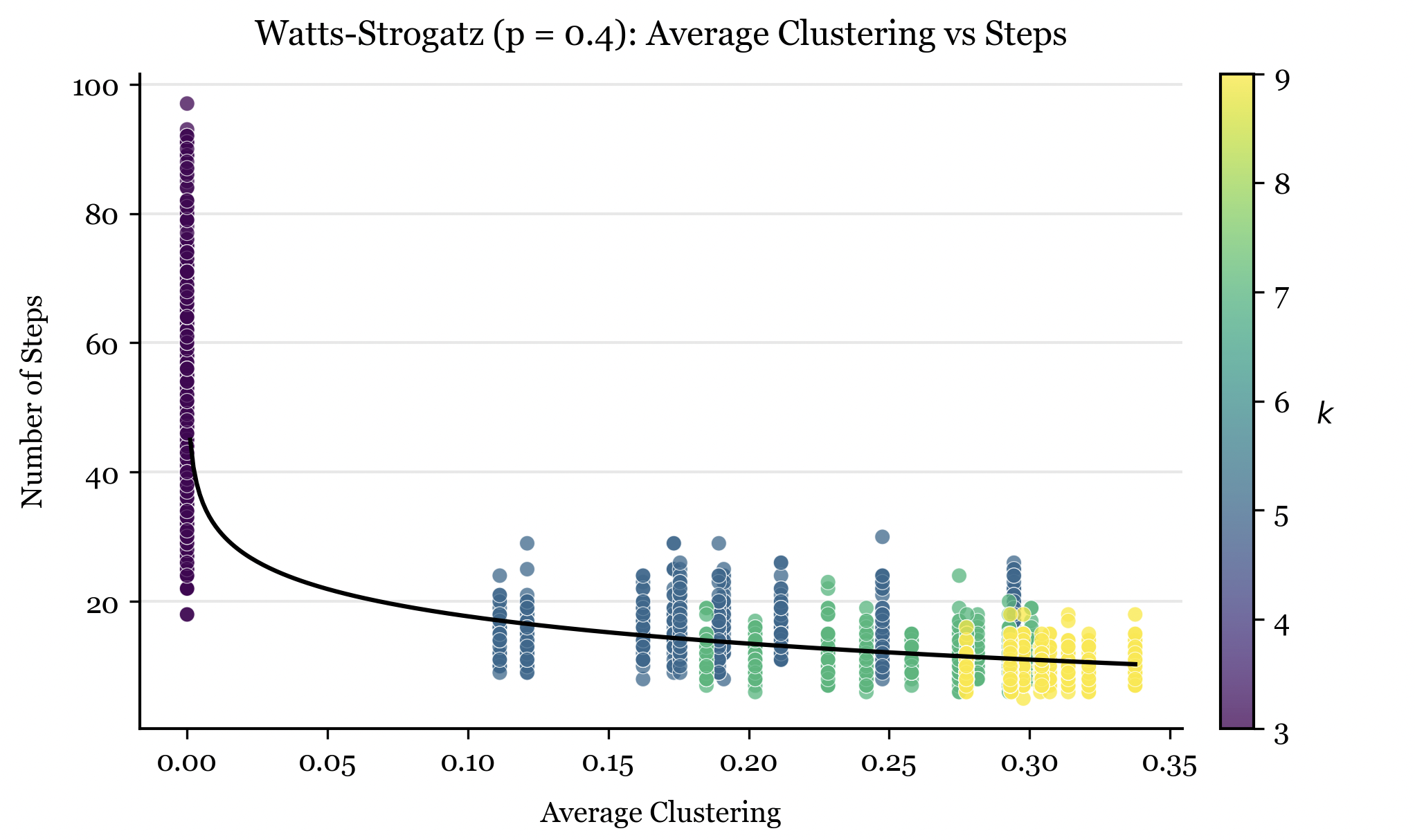}
    \caption{Watts-Strogatz model of $wf(G)$ compared to the average clustering for all tests when $p = 0.4$.}
    \label{fig:P0.4Clustering}
\end{figure}

\begin{figure}[htbp]
    \centering
    \includegraphics[width=0.85\linewidth]{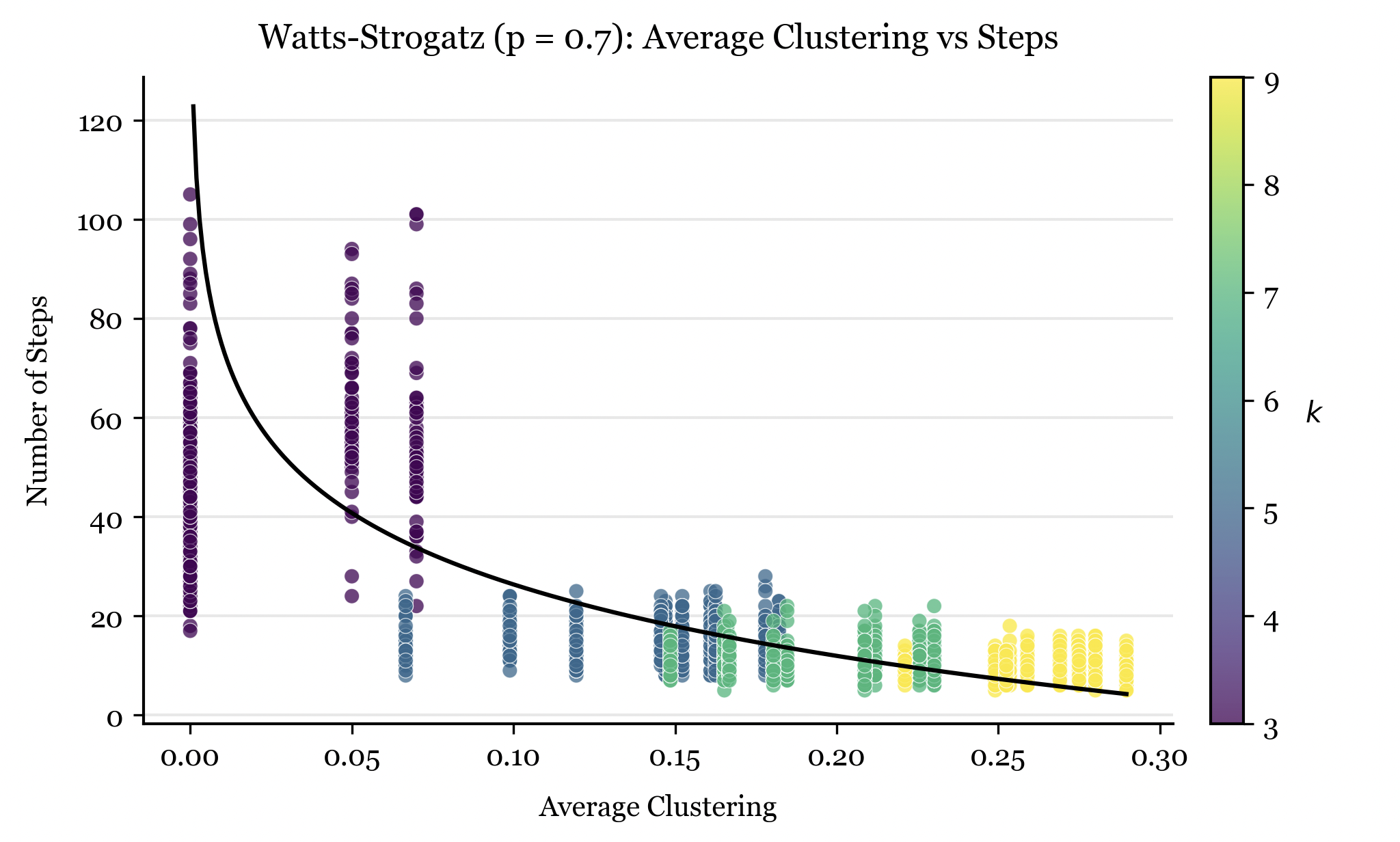}
    \caption{Watts-Strogatz model of $wf(G)$ compared to the average clustering for all tests when $p = 0.7$.}
    \label{fig:P0.7Clustering}
\end{figure}

\newpage

\begin{figure}[htbp]
    \centering
    \includegraphics[width=0.85\linewidth]{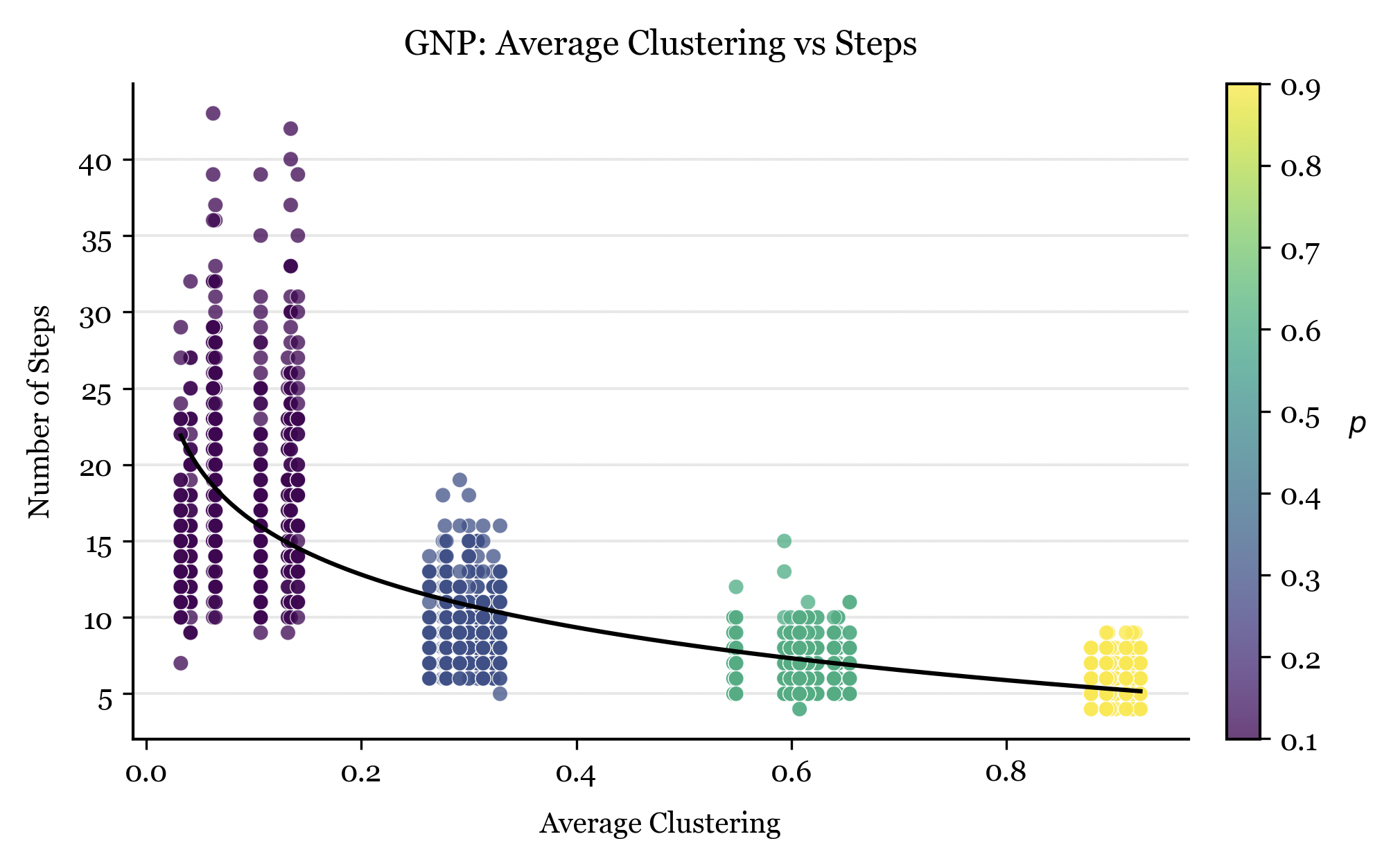}
    \caption{GNP model of $wf(G)$ compared to the average clustering for all tests.}
    \label{fig:GNPClustering}
\end{figure}

\begin{figure}[htbp]
    \centering
    \includegraphics[width=0.85\linewidth]{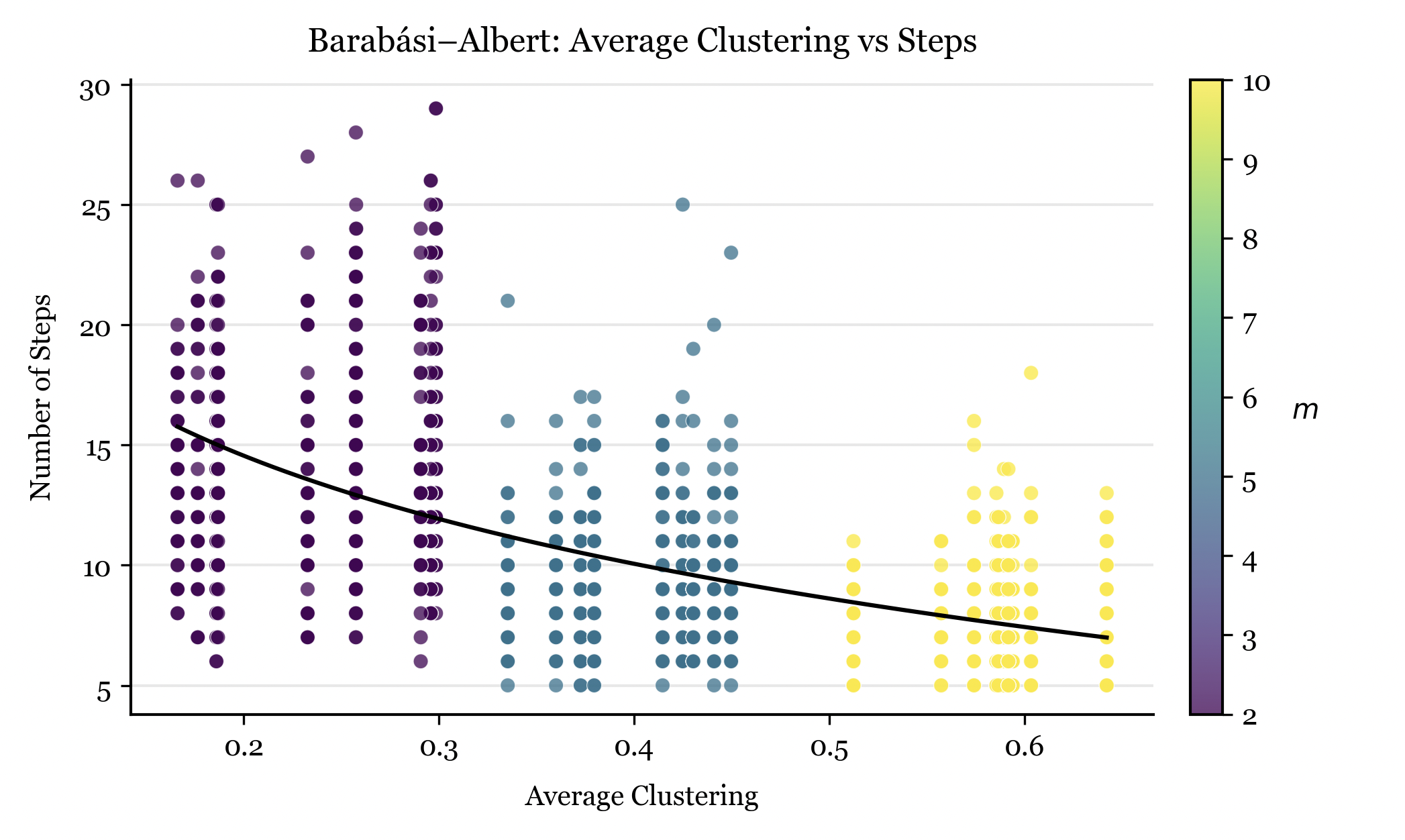}
    \caption{Barab\'asi–Albert model of $wf(G)$ compared to the average clustering for all tests.}
    \label{fig:PAClustering}
\end{figure}

\clearpage

\begin{figure}[htbp]
    \centering
    \includegraphics[width=0.85\linewidth]{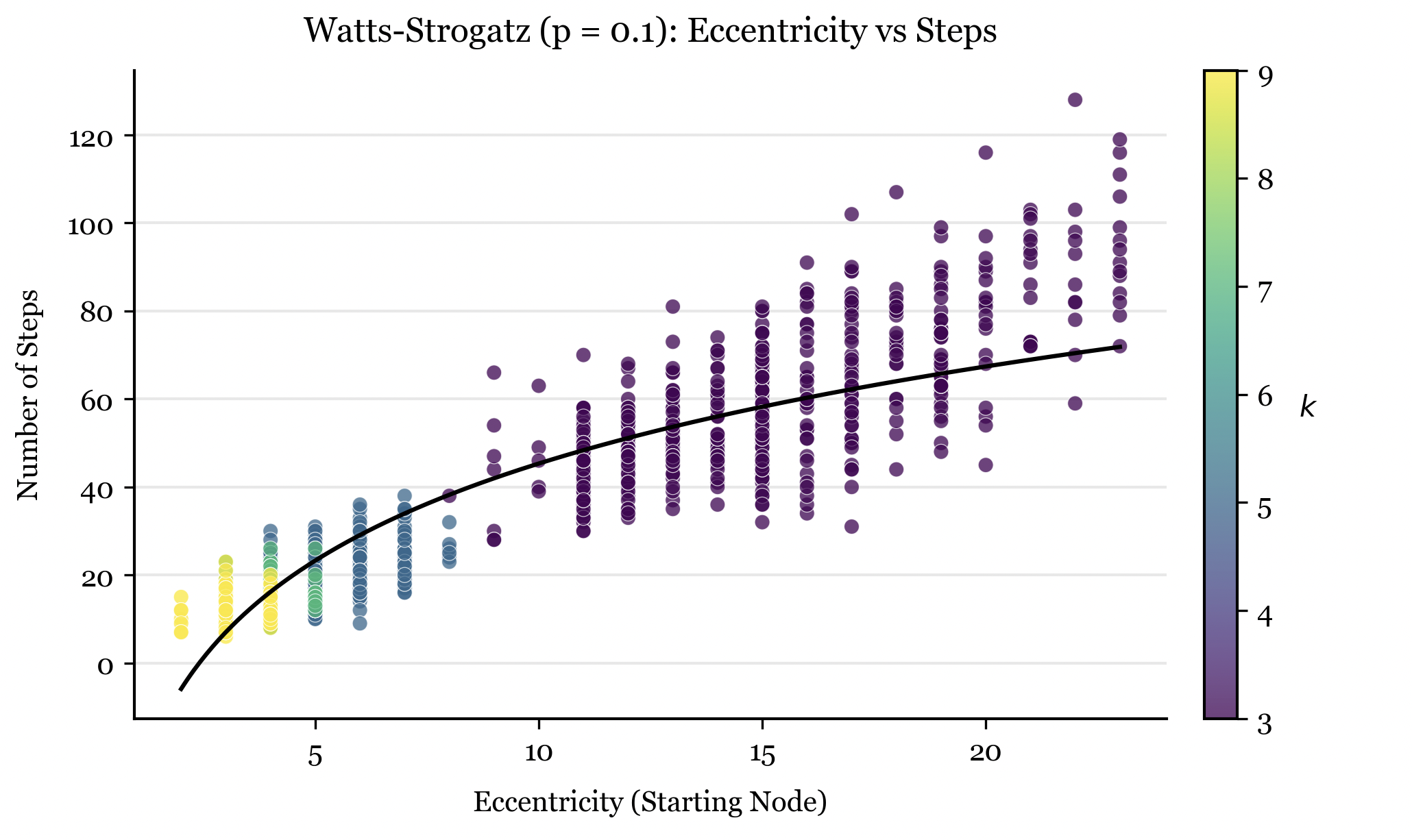}
    \caption{Watts-Strogatz model of $wf(G)$ compared to the average Eccentricity from the starting vertex for all tests when $p = 0.1$.}
    \label{fig:P0.1Eccentricity}
\end{figure}

\begin{figure}[htbp]
    \centering
    \includegraphics[width=0.85\linewidth]{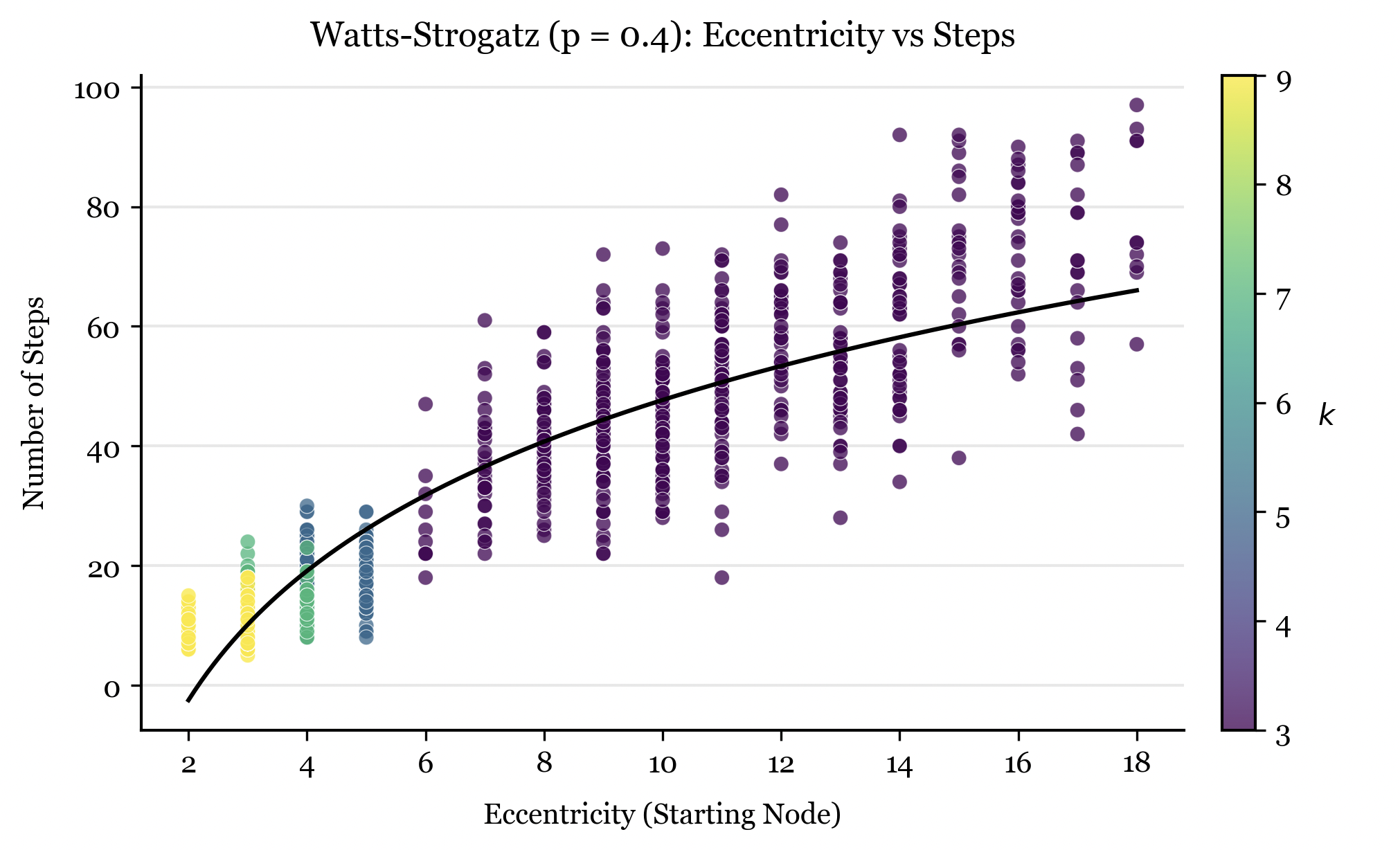}
    \caption{Watts-Strogatz model of $wf(G)$ compared to the average Eccentricity from the starting vertex for all tests when $p = 0.4$.}
    \label{fig:P0.4Eccentricity}
\end{figure}

\begin{figure}[htbp]
    \centering
    \includegraphics[width=0.85\linewidth]{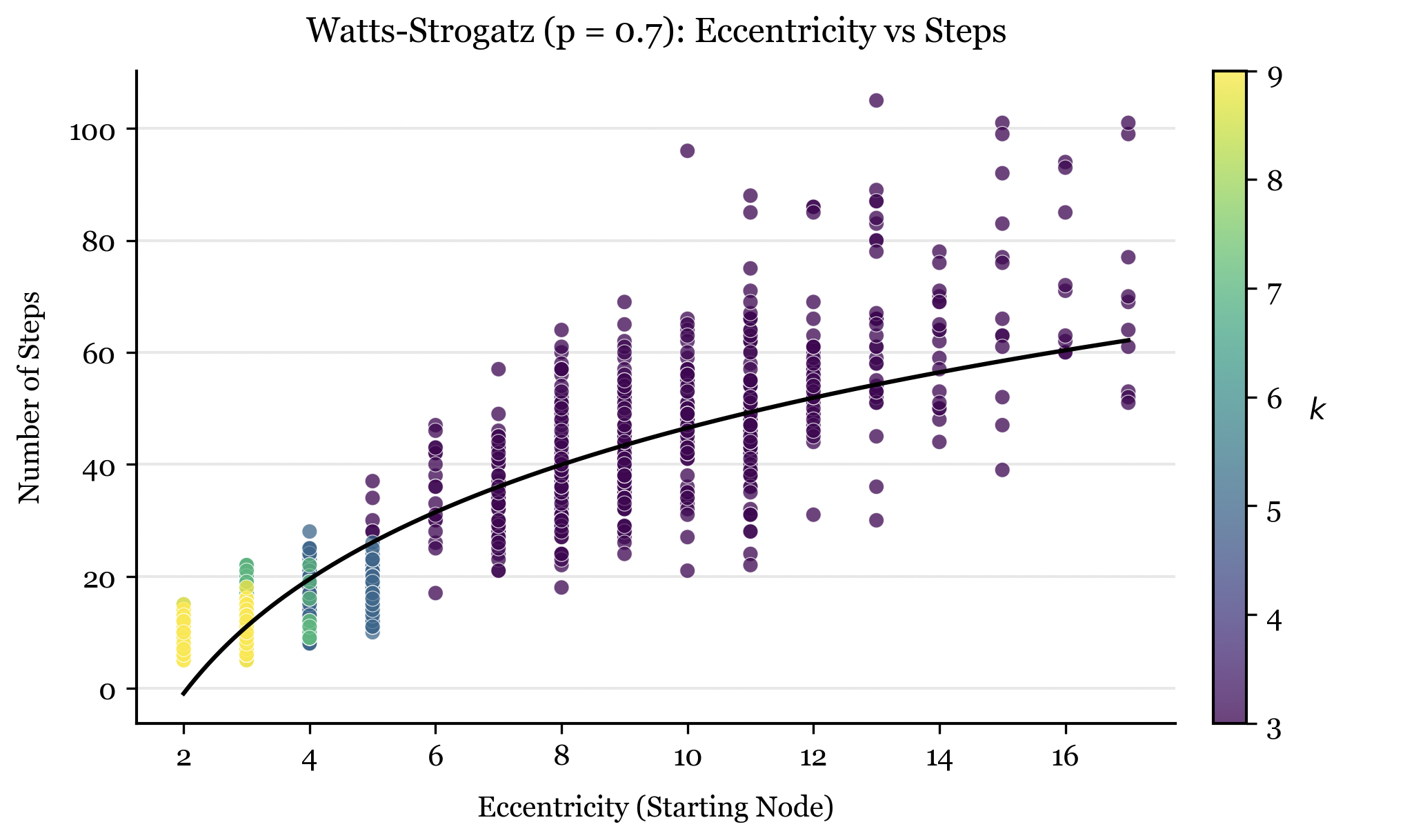}
    \caption{Watts-Strogatz model of $wf(G)$ compared to the average Eccentricity from the starting vertex for all tests when $p = 0.7$.}
    \label{fig:P0.7Eccentricity}
\end{figure}

\newpage

\begin{figure}[htbp]
    \centering
    \includegraphics[width=0.85\linewidth]{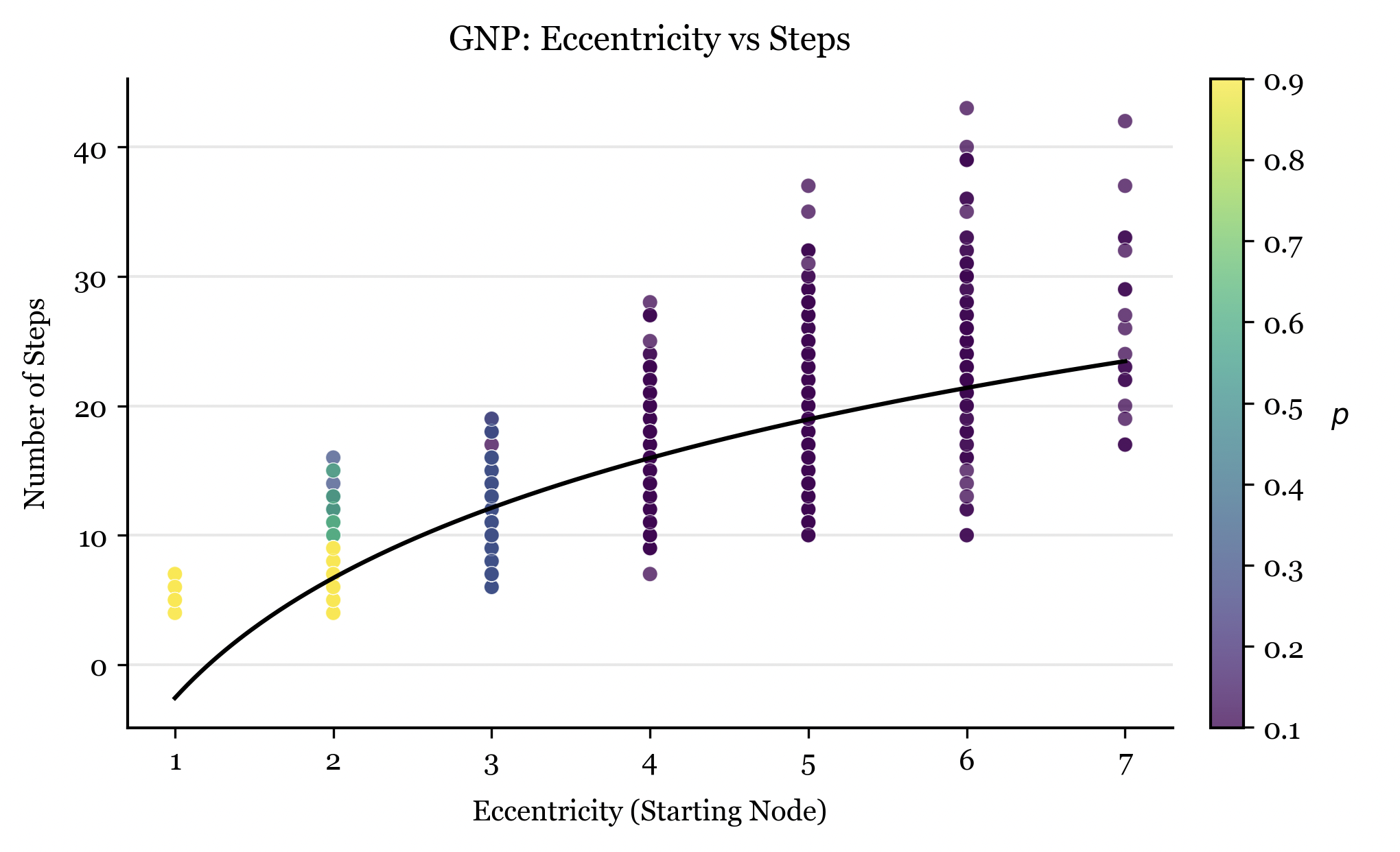}
    \caption{GNP model of $wf(G)$ compared to the average Eccentricity from the starting vertex for all tests.}
    \label{fig:GNPEccentricity}
\end{figure}

\begin{figure}[htbp]
    \centering
    \includegraphics[width=0.85\linewidth]{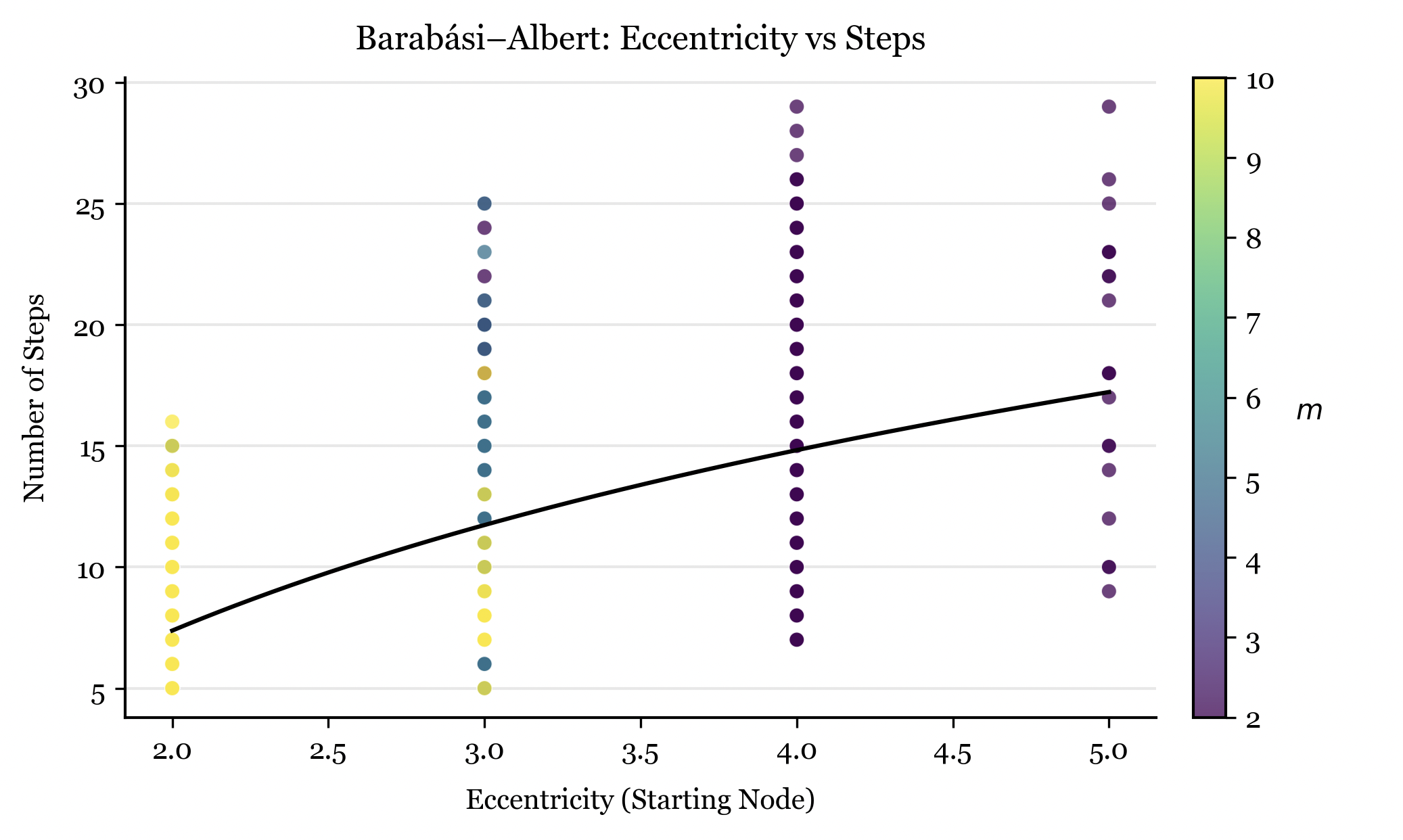}
    \caption{Barab\'asi–Albert model of $wf(G)$ compared to the average Eccentricity from the starting vertex for all tests.}
    \label{fig:PAEccentricity}
\end{figure}

\begin{figure}[htbp]
    \centering
    \includegraphics[width=0.85\linewidth]{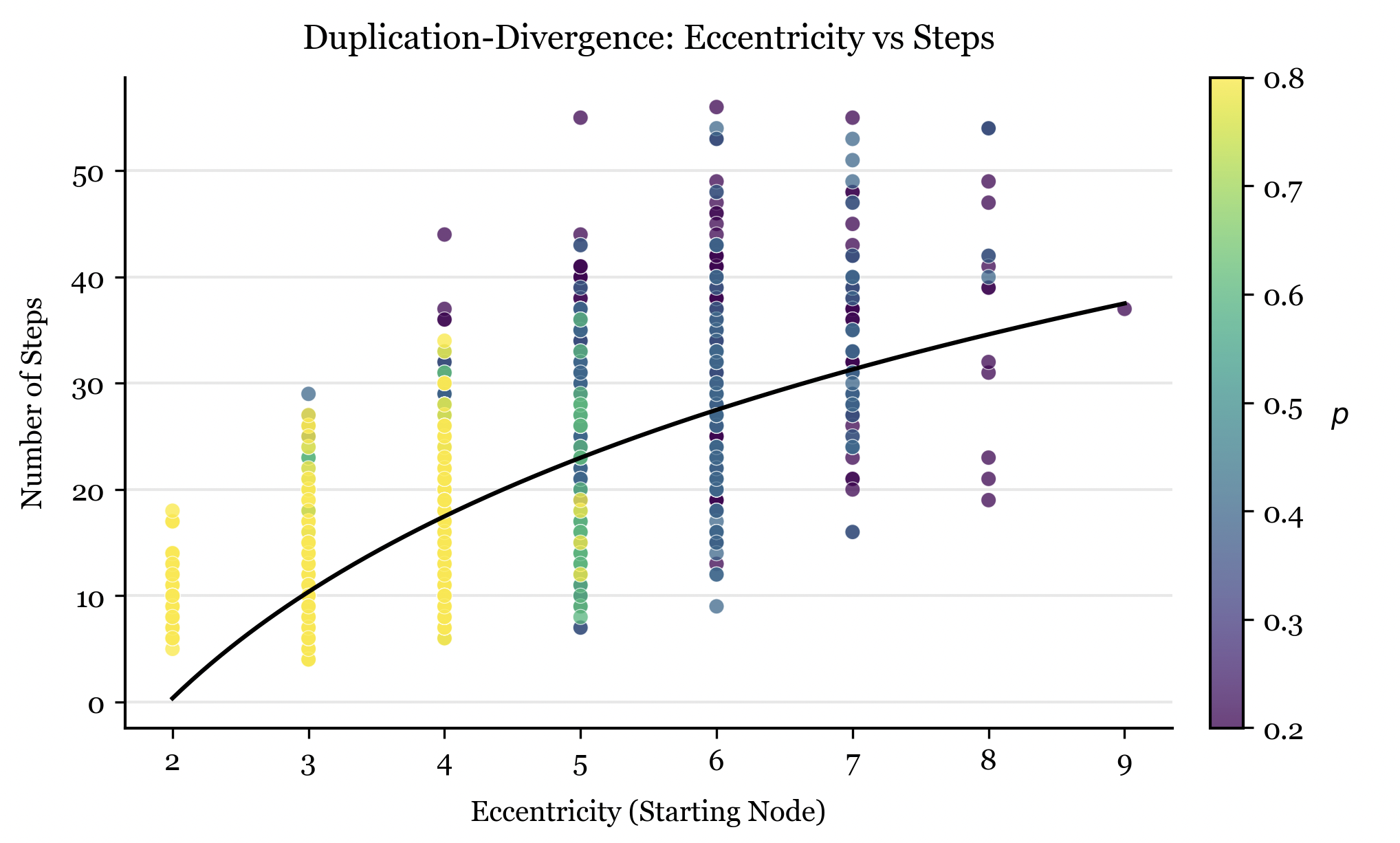}
    \caption{Duplication–Divergence model of $wf(G)$ compared to the average Eccentricity from the starting vertex for all tests.}
    \label{fig:DDEccentricity}
\end{figure}

\end{document}